\documentclass[11pt]{article}
\usepackage{arxiv}
\usepackage{amsmath,amssymb,amsthm,newtxmath,authblk,etoolbox}
\usepackage{xcolor,algorithm}
\usepackage[numbers,sort&compress]{natbib}
\usepackage[hidelinks]{hyperref}
\newtheorem{proposition}{Proposition}
\newtheorem{lemma}{Lemma}
\renewcommand{\shorttitle}{Sampling and Counting Equilibria}
\date{December, 2026}
\makeatletter
\patchcmd{\@maketitle}{\vskip 0.4in \@minus 0.1in}{\vskip 0.04in}{}{}
\makeatother
\usepackage[T1]{fontenc}
\usepackage{graphicx,booktabs,tabularx}
\usepackage{placeins,microtype,algorithmic}

\title{Sampling and Counting Equilibria of Nonlinear Dynamical Systems
with a Jacobian-Corrected Residual Ensemble}
\author[1,2]{James Chok\thanks{\href{mailto:james.chok@ed.ac.uk}{james.chok@ed.ac.uk}}\hspace{0.5em}}
\affil[1]{School of Mathematics and Maxwell Institute for Mathematical Sciences,\protect\\
University of Edinburgh, United Kingdom}
\affil[2]{School of Mathematics and Statistics, UNSW Sydney, Australia}
\graphicspath{{figures/}}
\hypersetup{
  pdfauthor={James Chok},
  pdftitle={Sampling and Counting Equilibria of Nonlinear Dynamical Systems with a Jacobian-Corrected Residual Ensemble},
  pdfkeywords={equilibria, Kac--Rice, parallel tempering, kinetic Langevin, stepping stones}
}

\newcommand{\dd}{\mathrm{d}}
\newcommand{\E}{\mathbb{E}}
\newcommand{\R}{\mathbb{R}}
\newcommand{\abs}[1]{\lvert #1\rvert}
\newcommand{\norm}[1]{\lVert #1\rVert}

\begin{document}
\pagecolor{white}
\color{black}
\maketitle

\begin{abstract}
Nonlinear systems can have too many equilibria to enumerate, including unstable states that forward simulations rarely approach. We give points more weight when the vector field is small, then multiply that weight by the absolute Jacobian determinant to correct for the local volume near each root. This correction gives isolated regular roots equal limiting mass. A Kac--Rice identity relates the integral of the corrected weight to the expected root count under Gaussian displacement. Parallel tempering exchanges states between temperatures. To estimate the integral, we use stepping stones based on ratios between successive temperatures. The Metropolis-adjusted kinetic Langevin updates use a smooth residual force to propose moves and the corrected energy to decide whether to accept them. In the longest 20-dimensional chain test, the 95\% interval covered the certified total of 3.49 billion roots. Yet the sampler recorded no stable draws, although the exact conditional stability law predicts about 720. In higher dimensions the total estimate itself drifted with sampling budget. For all 12 pairs of 25-oscillator Kuramoto networks, degree-preserving rewiring increased the estimated phase-locked count at both noise scales. In the 12-species ecological control, the estimated count of a rare turnover-sensitive class was about 45\% below the independent census point estimates at 33,000 sweeps per run.
\end{abstract}

\par

\section{Introduction}

Counting only attractors can miss much of the equilibrium structure of an autonomous ODE $\dot x=F(x)$, because saddles and repellers are roots of $F$ too, and changes in the number or stability of these roots can organize transitions between attractors \cite{kuznetsov2004}. In applications, we may want to know how many equilibria of a given type lie in a domain and how that number responds to perturbations. This question arises for locked phases in power-grid models \cite{dorfler2013}, coexistence states in ecological communities \cite{ros2023}, and multistationarity in chemical reaction networks \cite{feinberg2019}.

Forward trajectories visit attractors according to how often the initial conditions fall in their basins. Multistart root finding can reach saddles and repellers. However, a root with a large convergence region can recur many times, so estimating the proportion of equilibria in a class requires controlling how much weight each root receives.

Homotopy continuation can enumerate isolated polynomial roots, but the generic total-degree construction can require on the order of $10^{15}$ paths in the larger ecology example even after eliminating the linear variables (Appendix~\ref{app:ecology-methods}). Although sparse or structure-exploiting methods can reduce that path budget \cite{huber1995,duff2019}, our aim is to estimate population summaries without enumerating every solution.

We use the vector field value $F(x)$ as a residual, giving high weight to points where it is small. On its own, that weighting gives more mass to roots surrounded by a large region of small residuals, so we use the absolute Jacobian determinant to correct for local volume. The integral of the resulting density measures how many roots a displaced system has on average, while draws from it tell us how that count is apportioned among classes. To move among separated regions of high mass, we run replicas at several temperatures and exchange states between neighboring temperatures. At each temperature we can propose moves using the smooth residual force and apply the determinant correction when deciding whether to accept them.

We start with a limiting theorem for the corrected density and develop a sampling and counting algorithm, which we then test numerically.
\begin{itemize}
 \item The determinant correction gives a uniform limiting distribution over regular equilibria under the isolated-root hypotheses, while a fixed-map Kac--Rice identity gives the finite-noise count without requiring an underlying energy function for the vector field.
 \item Parallel tempering lets replicas transfer states across temperatures. Within each replica, we use a surrogate-force kinetic Langevin update to avoid differentiating the determinant and an exact endpoint test to preserve the corrected target. From the same simulation we estimate the count using successive normalizing-constant ratios.
 \item We compare the estimates with exact certificates, quadrature and independent root censuses. These checks distinguish sampling error in the total from finite-noise bias and from failure to sample rare equilibrium classes.
\end{itemize}

After deriving the population law and count in Section~\ref{sec:ensemble}, we describe the sampler and its normalization in Section~\ref{sec:pt}. We check the sampler and normalization against exact references in Section~\ref{sec:validation} before applying the method to oscillators and ecology in Section~\ref{sec:applications}.

\section{Related work}
\label{sec:related-work}

\paragraph{Counting zeros and critical points}
Kac--Rice formulas give expected zero counts \cite{kac1943,rice1945,adler2007,azais2009}. For random energy landscapes, combining them with random matrix theory also gives expected critical-point counts by index \cite{fyodorov2004,auffinger2013}. Here the random field is $F-Y$, with a fixed vector field $F$ and the same Gaussian displacement $Y$ at every position, so the area formula gives the first-moment identity directly \cite{evansgariepy2015}. We turn its integrand into a probability density and estimate the integral numerically.

\paragraph{Sampling near constraints}
In sampling on submanifolds, projections keep proposals on the constraint surface, and ambient conditional laws include a coarea factor \cite{zappa2018,lelievre2019}. Our constraints have as many components as there are coordinates, so at a fixed residual the regular solutions are isolated points. The absolute Jacobian determinant cancels the inverse-Jacobian weight of each local inverse. By allowing a range of residuals, we soften the constraint and let proposals in the ambient space move between branches. At a nonzero smoothing scale, the count averages over displaced right-hand sides.

\paragraph{Solving for equilibria}
Numerical continuation follows solution paths for polynomial systems, for example in \texttt{Bertini} \cite{bates2013} and \texttt{HomotopyContinuation.jl} \cite{breiding2018}. Polyhedral homotopy can shorten the path list by exploiting sparse monomials, and monodromy can generate additional solutions by following loops in coefficient space \cite{huber1995,duff2019}. Deflation removes known solutions from the search, while gentlest ascent and string methods target saddles or transition paths \cite{farrell2015,e2011,e2002}. These methods help locate or enumerate individual equilibria. For a population summary that does not require a full list, we use the corrected ensemble.

\paragraph{Proposals and normalizers}
Our proposals use persistent-momentum generalized hybrid Monte Carlo \cite{horowitz1991,bourabee2024} and the two-stage Blanes--Casas--Sanz-Serna splitting \cite{blanes2014}. To move configurations between temperatures, we use odd--even replica exchange \cite{syed2022}. Thermodynamic integration, annealed importance sampling, bridge sampling and sequential Monte Carlo use related paths or ratios to estimate normalizing constants \cite{friel2008,neal2001,meng1996,delmoral2006}. Stepping stones \cite{xie2011} estimate a ratio at each neighboring pair of temperatures. We can therefore reuse the replica draws for both the count and statistics on equilibria.

\section{The Jacobian-corrected residual ensemble}
\label{sec:ensemble}
\label{sec:count}

Write $J(x)=DF(x)$, $D(x)=\det J(x)$, and $\varepsilon>0$. The residual energy $U_0$ penalizes large residuals, while the corrected potential $U$ defines the unnormalized weight $\rho_\varepsilon$ through
\begin{equation}
 U_0(x)=\frac{\norm{F(x)}^2}{2\varepsilon^2},\qquad
 U(x)=U_0(x)-\log\abs{D(x)},\qquad
 \rho_\varepsilon(x)=\abs{D(x)}e^{-U_0(x)}.
 \label{eq:potential}
\end{equation}
The effect of the correction can be seen on one inverse branch. Near a regular root $r$, changing variables to $y=F(x)$ gives asymptotic mass $(2\pi\varepsilon^2)^{d/2}/\abs{D(r)}$ under the residual-only density. The correction cancels the inverse determinant, but the local width still depends on $\varepsilon J(r)^{-1}$. Equal masses can therefore have different peak heights and shapes. At $D=0$ the corrected density vanishes.

To count the equilibria after displacement, let $n(y)$ count regular preimages of $y$ and set $Z_\varepsilon=\int_{\R^d}\rho_\varepsilon(x)\,\dd x$. The area formula \cite{evansgariepy2015} gives the Kac--Rice identity for $F(x)-Y$, where the same $Y$ is used at every $x$,
\begin{equation}
 N_\varepsilon
 =\frac{Z_\varepsilon}{(2\pi\varepsilon^2)^{d/2}}
 =\int_{\R^d}\frac{e^{-\norm{y}^2/(2\varepsilon^2)}}{(2\pi\varepsilon^2)^{d/2}}
    n(y)\,\dd y,
 \qquad Y\sim\mathcal{N}(0,\varepsilon^2 I_d).
 \label{eq:count}
\end{equation}
Thus $N_\varepsilon$ is the expected number of equilibria of the displaced system. To count within a domain, restrict both the preimages and the integral to that domain. Inserting a measurable class indicator gives the expected count in that class. The ratio of that count to the expected total gives the class mass under the cold law $\rho_\varepsilon/Z_\varepsilon$, the normalized density at the coldest temperature. A displacement with more roots contributes more to this share.

\begin{proposition}[Isolated-root limit]\label{prop:uniform-roots}
Suppose $F:\R^d\to\R^d$ is $C^1$ and proper, its zeros are nonempty, finite and regular, and $Z_{\varepsilon_0}<\infty$ for some $\varepsilon_0>0$. Then $N_\varepsilon$ tends to the number of zeros as $\varepsilon\downarrow0$, and $\rho_\varepsilon/Z_\varepsilon$ converges weakly to the uniform law on them.
\end{proposition}
\begin{proof}
Choose disjoint inverse neighborhoods of the zeros. Properness ensures that for some $\delta>0$ the entire preimage of $\norm{y}<\delta$ is contained in those neighborhoods. Otherwise, a sequence of points outside them with residual tending to zero would have a convergent subsequence to another zero outside them. Decrease $\delta$ so each branch covers the ball. On each branch the Jacobian cancels under change of variables, and the integral divided by $(2\pi\varepsilon^2)^{d/2}$ tends to one. Outside the preimage of that ball, the integral is bounded by $Z_{\varepsilon_0}\exp[-\delta^2(\varepsilon^{-2}-\varepsilon_0^{-2})/2]$. This contribution still tends to zero after division by $(2\pi\varepsilon^2)^{d/2}$. With a bounded continuous test function inserted, the normalized integral on each branch tends to its value at the corresponding root. Taking the ratio proves weak convergence.
\end{proof}

We fix $\varepsilon$ when sampling, so the estimator targets $N_\varepsilon$. To infer a count for the undisplaced system, we also need a bound or correction for smoothing.

\begin{figure}[tb]
 \centering
 \includegraphics[width=\linewidth]{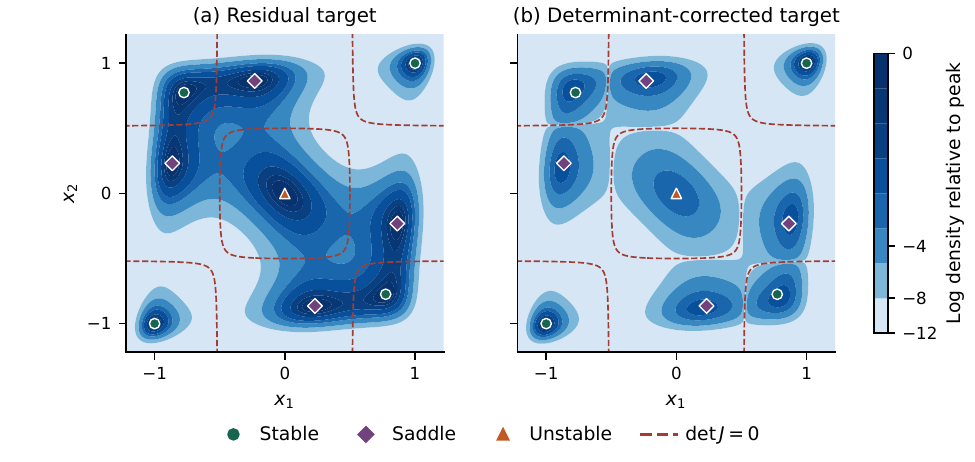}
 \caption{Log densities for the bistable system at $\varepsilon=0.10$ (Section~\ref{sec:benchmark}). Dashed curves locate $D=0$, where the corrected density vanishes but the residual-only force remains defined. Each panel uses its own maximum as the log-density reference.}
 \label{fig:geometry}
\end{figure}
\section{Surrogate parallel tempering}
\label{sec:pt}

\subsection{Target and local proposal}

Parallel tempering runs one replica at each rung of an inverse-temperature ladder, ordered from cold to hot as $\beta_1=1>\cdots>\beta_K$. Full-energy tempering uses the position weights $w_\beta(x)=\exp[-\beta U(x)]$. With a normalized hot reference $q$ in the coordinates used for simulation, we can instead use $w_\beta=q^{1-\beta}\rho_\varepsilon^\beta$, with coordinate volume included in $\rho_\varepsilon$. The two paths agree at the cold rung. At the hot end, a compact uniform reference or a normalized $q$ makes a rung at $\beta=0$ possible. Each replica has standard Gaussian momentum. The joint invariant density is therefore proportional to $\prod_{k=1}^K w_{\beta_k}(x_k)e^{-\norm{p_k}^2/2}$.

Differentiating the correction exposes the difficulty with using the full force near a determinant zero. Where $J$ is differentiable and nonsingular,
\begin{equation}
 \partial_i U(x)
 =\frac{[J(x)^\top F(x)]_i}{\varepsilon^2}
 -\operatorname{tr}\bigl[J(x)^{-1}\partial_i J(x)\bigr].
 \label{eq:direct-gradient}
\end{equation}
The trace term requires derivatives of $J$ and becomes sensitive when singular values are small. Since the corrected potential diverges at $D=0$, exact continuous Hamiltonian dynamics at finite energy stay within a nonsingular component. To propose a move across a determinant-zero interface, we use the residual force $\nabla U_0=J^\top F/\varepsilon^2$, with smooth reference and chart terms where applicable. The Metropolis test still evaluates $U$ or its full chart analogue at the two endpoints. Although the smooth force makes these proposals possible, residual barriers remain and neighboring targets may still overlap poorly.

The local update is Metropolis-adjusted kinetic Langevin (MAKLA). As in generalized HMC, it carries momentum from one step to the next and reverses it on rejection \cite{horowitz1991,bourabee2024,chok2025,chok2026}. We use the kick-first BCSS-2 splitting of Blanes, Casas, and Sanz-Serna \cite[Eq.~(6.4) and Sec.~6.2]{blanes2014}. Its kick coefficient $b=(3-\sqrt{3})/6\approx 0.21132$ is their closed-form approximation to the $0.21178\ldots$ minimizer of the Gaussian energy-error criterion. With shared preconditioner factor $L$, a kick of duration $a$ subtracts $aL^\top$ times the surrogate force from $p$, and a drift adds $aLp$ to $x$. On the full-energy path the force is $\beta\nabla U_0$. Write $\Phi_{h_k}$ for the splitting map and $R(x,p)=(x,-p)$. Because the splitting preserves volume and satisfies $R\circ\Phi_{h_k}\circ R=\Phi_{h_k}^{-1}$, the Metropolis proposal $T_k$ is a volume-preserving involution. The update is
\begin{align*}
 T_k &= R\circ\Phi_{h_k}, \qquad T_k^2=I,\\
 \mathcal K_k &= \mathcal O_k\circ R\circ\mathrm{MH}(T_k,H_{\beta_k}),
 \qquad H_\beta(x,p)=-\log w_\beta(x)+\tfrac12\norm{p}^2.
\end{align*}
The endpoint test uses $H_{\beta_k}$. On acceptance the two momentum reversals cancel, leaving the proposed momentum in place. On rejection the update reverses the incoming momentum. The Ornstein--Uhlenbeck refresh $\mathcal O_k$ preserves the Gaussian momentum law. Algorithm~\ref{alg:surrogate} combines these steps with exchanges in one sweep of parallel tempering with MAKLA (PT-MAKLA).

\begin{algorithm}[tb]
 \caption{One sweep of parallel tempering with surrogate-force MAKLA}\label{alg:surrogate}
 \begin{algorithmic}[1]
  \FOR{each rung $k$}
   \IF{an exact reference refresh is used at rung $k$}
    \STATE Redraw position and momentum from their reference laws.
   \ELSE
    \STATE Propose $(y,p')=\Phi_{h_k}(x,p)$ by alternating kicks
    $bh_k,(1-2b)h_k,bh_k$ with two drifts of length $h_k/2$.
    \STATE Keep $(y,p')$ with probability
    $1\wedge e^{H_{\beta_k}(x,p)-H_{\beta_k}(y,p')}$,
    otherwise keep $(x,-p)$.
    \STATE Refresh $p\leftarrow\gamma p+\sqrt{1-\gamma^2}\,\xi$,
    with $\xi\sim\mathcal N(0,I)$ and $\gamma=e^{-1/6}$.
   \ENDIF
  \ENDFOR
  \IF{this is an exchange sweep}
   \STATE Propose swaps on the current odd or even set of disjoint pairs.
   \STATE Test the joint position-weight ratios and swap momenta and
   cached states on acceptance. Alternate parity for the next exchange.
  \ENDIF
 \end{algorithmic}
\end{algorithm}

\subsection{Exchange, adaptation, and work}

We alternate exchanges on odd and even pairs as in Syed et al.~\cite{syed2022}. With the full-energy log swap ratio $(\beta_i-\beta_j)[U(x_i)-U(x_j)]$, either set of disjoint swaps preserves the joint target. Their composition therefore preserves it as well. A labeled configuration completes a round trip when it returns to the cold rung after reaching the hottest rung. This measures travel along the temperature ladder without requiring a visit to any particular equilibrium class.

Each independent run simulates a full ladder, and the C++ sampler executes runs in parallel. During warmup we adapt the adjacent temperature gaps, position preconditioner and step sizes, then freeze them before retaining draws. Appendix~\ref{app:implementation} gives settings and costs.

We cache the current gradient and determinant, so a local proposal at positive inverse temperature needs two new surrogate force evaluations and one new Jacobian determinant. Exchange uses the stored energies. On the reference path we can also propose a small coordinate block from its reference distribution. That update uses a separate Metropolis test.

\subsection{Stepping stones}

For the count, read the ladder from hot to cold as $t_0<\cdots<t_{K-1}=1$, with $t_j=\beta_{K-j}$. If $Z(t)=\int w_t(x)\,\dd x$ and $\E_t$ denotes expectation under $w_t/Z(t)$, each expectation below gives the ratio of two neighboring normalizing constants. Multiplying the ratios gives
\begin{equation}
 Z(1)=Z(t_0)\prod_{j=0}^{K-2}
       \E_{t_j}\!\left[\frac{w_{t_{j+1}}(X)}{w_{t_j}(X)}\right].
 \label{eq:stepping-stone}
\end{equation}
We estimate each expectation with draws from the warmer rung \cite{xie2011}. The ratio is $(\rho_\varepsilon/q)^{t_{j+1}-t_j}$ on the reference path and $e^{-(t_{j+1}-t_j)U}$ on the full-energy path. A known hot normalizer anchors the product directly, but neighboring rungs must still overlap, including the reference and the first colder rung. A uniform hot reference on $\R^d$ has infinite volume. For the unbounded benchmarks we therefore use quadrature or an importance bridge at positive $t_0$.

We form the product in log space for each run and average the estimates on the normalizer scale. Unless otherwise indicated, nominal 95\% intervals are Student intervals across independent runs, with four degrees of freedom for five runs or 19 for 20 runs. The periodic validation in Sections~\ref{sec:larger-chains}--\ref{sec:count-budget} uses 20 runs unless indicated otherwise. For display, we intersect count intervals with $[0,\infty)$ if the lower endpoint is negative. For coverage, however, we use the unclipped intervals.

\section{Validation with exact references}
\label{sec:validation}

Quadrature measures count and mode-mass error at a fixed noise scale. The periodic-chain certificate supplies an exact total and exact stability frequencies, so we can check whether getting the total right is enough to recover rare classes. The force comparison asks which sampler estimates the total most accurately at comparable cost, while the dimension, budget and coverage studies test how much confidence to place in a count interval as the problem gets larger.

\subsection{Two-dimensional bistable system}
\label{sec:benchmark}

The coupled bistable system has only nine roots, so we can check the count and the weight of each region separately. Its residual is
\begin{equation}
 F_i(x)=x_i-x_i^3-\kappa(x_i-x_{3-i}),\qquad \kappa=0.2,\quad i=1,2.
\end{equation}
For $s=x_1+x_2$ and $a=x_1-x_2$, the equilibrium conditions factor as $s[1-(s^2+3a^2)/4]=0$ and $a[0.6-(3s^2+a^2)/4]=0$. The unstable origin, stable diagonal roots $\pm(1,1)$, stable antidiagonal roots $\pm(\sqrt{0.6},-\sqrt{0.6})$, and four mixed saddles have absolute determinants $0.60$, $4.80$, $0.96$, and $0.96$, respectively. The mixed roots follow from independent signs of $s=\pm\sqrt{0.4}$ and $a=\pm\sqrt{1.2}$. The residual-only density therefore assigns the origin eight times the limiting mass of each diagonal root, whereas the corrected density gives each regular root limiting mass $1/9$.

For each noise scale and starting protocol, all five independent C++ runs discovered all nine roots, whether started at random or at equilibria. A root counts as discovered once a draw falls within Euclidean distance $0.10$ of it. To assess the accuracy of mode masses, we assign each draw to the nearest root and compare the resulting cell masses with independent quadrature over the nine Voronoi cells. We report that discrepancy as total variation (TV), half the sum of the absolute mass errors. Table~\ref{tab:sampling} gives the random-start diagnostics after 20,000 production sweeps. Acceptance at the cold rung stayed close to the 90\% adaptation target at every scale.

\begin{table}[tb]
 \centering\small
 \caption{Diagnostics for five random-start runs of 20,000 production sweeps each. TV compares the pooled cold cell masses with finite-noise quadrature. Minimum effective sample size per second (ESS/s) is the smallest value across the nine cell indicators in the serial draws.}
 \label{tab:sampling}
 \begin{tabular}{@{}rrrrr@{}}
 \toprule
 $\varepsilon$ & Cold acceptance & Mode-mass TV & Min. ESS/s & Round trips\\
 \midrule
 0.05 & $90.13\%$ & 0.033 & 2,673 & 1,348 \\
 0.10 & $90.05\%$ & 0.040 & 4,567 & 1,935 \\
 0.20 & $90.31\%$ & 0.019 & 8,905 & 2,760 \\
 \bottomrule
 \end{tabular}
\end{table}

\begin{figure}[tb]
 \centering
 \includegraphics[width=\linewidth]{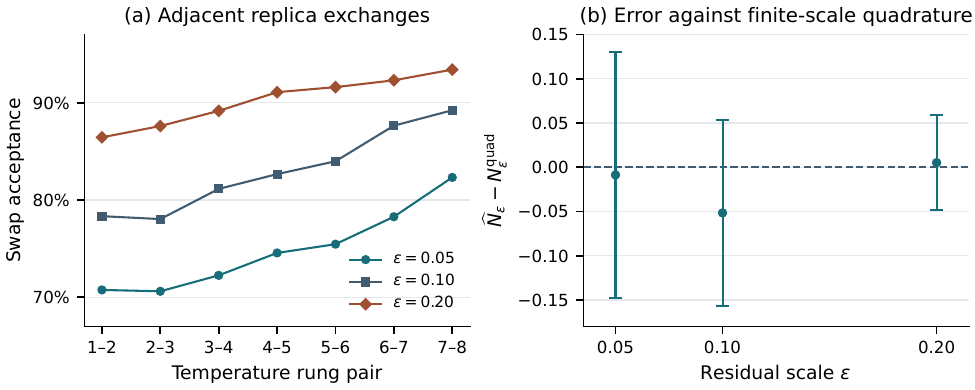}
 \caption{Two-dimensional C++ benchmark. Left, acceptance rates for adjacent swaps in the 20,000-sweep random-start runs. Right, signed errors in smoothed counts relative to quadrature after 100,000 sweeps. The nominal 95\% intervals use five random-start runs. Section~\ref{sec:coverage} assesses their coverage.}
 \label{fig:results}
\end{figure}

\begin{table}[tb]
 \centering\small
 \caption{Counts estimated by stepping stones from five random-start runs of 100,000 production sweeps each. Brackets give nominal 95\% intervals across runs. The last column gives the difference between the quadrature count at finite noise and the exact undisplaced count of nine.}
 \label{tab:count}
 \begin{tabular}{@{}rrrrrr@{}}
 \toprule
 $\varepsilon$ & $\widehat Z_\varepsilon$ & Quad.\ $Z_\varepsilon$ & $\widehat N_\varepsilon$ [95\% interval] & Quad.\ $N_\varepsilon$ & $N_\varepsilon-9$\\
 \midrule
 0.05 & 0.139538 & 0.139674 & 8.8833 [8.7441, 9.0225] & 8.8919 & $-0.1081$ \\
 0.10 & 0.493472 & 0.496712 & 7.8539 [7.7488, 7.9589] & 7.9054 & $-1.0946$ \\
 0.20 & 1.525875 & 1.524565 & 6.0713 [6.0175, 6.1250] & 6.0661 & $-2.9339$ \\
 \bottomrule
 \end{tabular}
\end{table}

The longer random-start runs estimated the smoothed count within 0.652\% of quadrature at each scale, with all three intervals covering their references. The equilibrium-start runs also discovered every root, yet the interval $[7.926, 8.058]$ at $\varepsilon=0.10$ missed the quadrature value $7.9054$. Section~\ref{sec:coverage} tests how often such intervals cover over repeated experiments.

Smoothing accounts for a much larger discrepancy than sampler error here. At $\varepsilon=0.20$, the finite-noise reference is about 6.07, whereas the undisplaced system has nine roots. Table~\ref{tab:count} reports the smoothing bias separately from the estimates of the smoothed count.

\subsection{Periodic chains in ten and twenty dimensions}
\label{sec:larger-chains}

Periodic chains provide a benchmark with many more roots and an exact reference. For $d=10$ or $20$, we use
\begin{equation}
 F_i(x)=x_i-x_i^3+\kappa(x_{i-1}-2x_i+x_{i+1}),\qquad \kappa=0.05.
 \label{eq:periodic-chain}
\end{equation}
The chain has $3^{10}=59{,}049$ roots in 10 dimensions and $3^{20}=3{,}486{,}784{,}401$ in 20. Lemma~\ref{lem:residual-cube} certifies these counts and the distribution of the instability index, the number of eigenvalues with positive real part. The same counts hold throughout the residual cube $\mathcal C$ defined by $\norm{F(x)}_\infty\leq0.208$. Let $P_\varepsilon$ be the corrected probability of this cube and $G_\varepsilon=[2\Phi(0.208/\varepsilon)-1]^d$ its mass under independent Gaussian residuals. The area identity then yields a cube-corrected estimator of the undisplaced count,
\begin{equation}
 N_\varepsilon P_\varepsilon=3^d G_\varepsilon,\qquad
 \widehat N_{\mathcal C}=
 \widehat N_\varepsilon\widehat P_\varepsilon/G_\varepsilon.
 \label{eq:cube-estimator}
\end{equation}
Since every branch within the cube has the same mass, we can compare observed stability frequencies with the certified ones. We also count the distinct branches visited to assess discovery. Appendix~\ref{app:implementation} explains how quadrature and importance sampling supply the hot normalizer.

\begin{table}[tb]
 \centering\footnotesize
 \setlength{\tabcolsep}{3pt}
 \caption{Periodic-chain counts and diagnostics. The longest experiment in each dimension uses 20 runs, and each shorter experiment uses five. Index TV is computed over certified draws. At $\varepsilon=0.05$ the Gaussian cube mass and the observed fraction in the cube are close to one, so the correction can be smaller than the displayed precision. Nominal 95\% intervals include variation in the importance bridge. Although $N_\varepsilon\leq3^d$, its Monte Carlo estimate can exceed the bound, as in two of the rows for 10 dimensions.}
 \label{tab:large-chains}
 \begin{tabular}{@{}rrrrrrr@{}}
 \toprule
 $\varepsilon$ & Runs & Sweeps & Branches & Index TV & Smoothed & \shortstack[l]{Cube-corrected\\count [95\% interval]}\\
 \midrule
 \multicolumn{7}{@{}l}{\textit{$d=10$, counts in thousands, reference 59.049}} \\
 0.05 & 5 & 40,000 & 1,935 & 0.035 & 57.648 & 57.646 [49.670, 65.622] \\
 0.05 & 20 & 160,000 & 22,916 & 0.009 & 59.232 & 59.231 [58.342, 60.120] \\
 0.10 & 5 & 40,000 & 3,214 & 0.032 & 59.106 & 60.504 [57.078, 63.929] \\
 \addlinespace
 \multicolumn{7}{@{}l}{\textit{$d=20$, counts in billions, reference 3.486784}} \\
 0.05 & 5 & 40,000 & 1,539 & 0.061 & 3.495 & 3.495 [3.078, 3.912] \\
 0.05 & 20 & 120,000 & 18,752 & 0.017 & 3.488 & 3.488 [3.371, 3.605] \\
 0.10 & 5 & 40,000 & 2,543 & 0.045 & 3.259 & 3.405 [2.827, 3.984] \\
 \bottomrule
 \end{tabular}
\end{table}

All six cube-corrected intervals contain the exact count. In the longest 20-dimensional experiment, the interval at $\varepsilon=0.05$ spans 96.69--103.38\% of the certified total (Table~\ref{tab:large-chains}). Smoothing can account for at most $0.064\%$ of the true count there, since the cube certificate and the global bound give $3^d G_\varepsilon\leq N_\varepsilon\leq3^d$. However, the correction is larger at $\varepsilon=0.10$.

\subsection{Coverage of rare stability classes}
\label{sec:rare-classes}

\begin{figure}[tb]
 \centering
 \includegraphics[width=\linewidth]{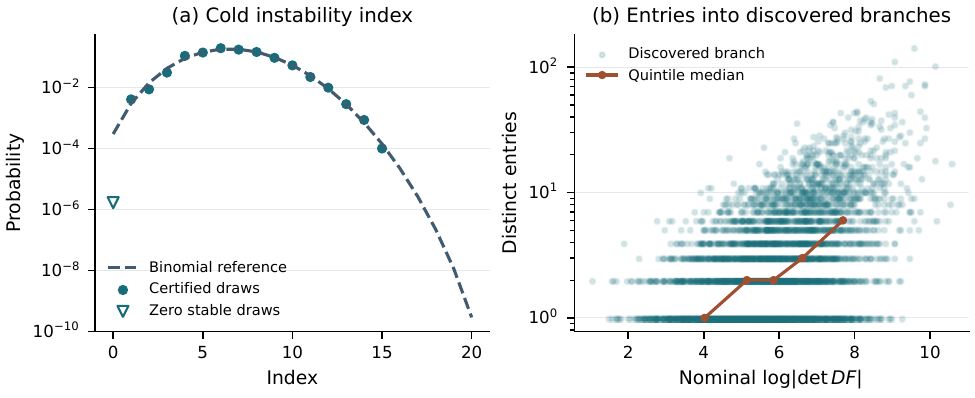}
 \caption{Certified cold draws in the five-run experiment in 20 dimensions at $\varepsilon=0.05$. Left, the index histogram and the exact $\operatorname{Binomial}(20,1/3)$ law. The stable index had zero observations and is plotted at the height of one draw. Right, the number of separate entries into a discovered branch against its determinant at the undisplaced root. The line connects medians for five equally sized determinant groups. Unvisited branches do not appear.}
 \label{fig:chain-index}
\end{figure}

In the longest 20-dimensional experiment, the count interval covered the certified total, yet none of the 2,398,502 certified draws were stable. At the exact conditional stable fraction of $0.0301\%$, about 720 stable draws would be expected. Table~\ref{tab:large-chains} gives the budget and the number of distinct branches visited.

In 10 dimensions the short-budget interval for the stable fraction, $1.026\%$ [$0.392\%$, $1.661\%$], fell below the exact $1.734\%$ after 40,000 sweeps in each of 20 runs. However, the pooled fraction had risen to 1.817\% by 160,000 sweeps. A separate budget experiment with five runs follows the approach to the reference over much longer trajectories (Figure~\ref{fig:stability-budget}).

Warm replicas may contribute to the missed stable class if they spend little time on branches leading to stable roots. On a regular inverse branch $x_r(y)$, full-energy tempering assigns the residual-cube mass
\begin{equation}
 \int_{\mathcal C} e^{-\beta\norm{y}^2/(2\varepsilon^2)}
      \abs{\det DF(x_r(y))}^{\beta-1}\,\dd y.
 \label{eq:warm-branch}
\end{equation}
For narrow residuals and fixed $\beta>0$, replacing the determinant by its value at the undisplaced root yields the factor $\abs{\det DF(r)}^{\beta-1}$, which favors smaller determinants on warm rungs. Cold entry frequencies, however, concern only the discovered branches and need not follow that weighting. In the five runs shown in Figure~\ref{fig:chain-index}, the Spearman correlation between the entry count and the nominal determinant was positive ($0.46$), but none of these runs in 20 dimensions visited the stable class.

The measured indices rose on warmer rungs in both dimensions, as the determinant approximation predicts. At the warm rungs compared in Table~\ref{tab:warm-index}, the histogram TV errors were $0.010$ in 10 dimensions and $0.018$ in 20. Few draws from the hottest rungs were in the cube, so the full profiles in Appendix~\ref{supp:chain} leave open which stage of exploration limits entry into stable branches.

The 40,000-sweep rung diagnostic in 20 dimensions also covered the exact total while recording no stable states among 799,484 certified cold draws. The independently seeded scaling experiment with a block metric (Section~\ref{sec:chain-scaling}) did record stable draws, but one run supplied all 423 and the other 19 had none. Thus pooling the runs hides this concentration of stable visits.
\FloatBarrier
\subsection{Force ablation and a discovery baseline}
\label{sec:ablation}

We hold the C++ replica-exchange kernel and $\varepsilon=0.05$ fixed while comparing forces. The exact-force variant uses the full gradient in \eqref{eq:direct-gradient} at each kick and reuses the cached starting gradient. It computes the inverse diagonal by a cyclic selected-inverse calculation, with dense pivoting as a fallback. The residual-reweighting variant samples an uncorrected ladder and recovers the corrected count by weighting cold draws by $|D|$. Its round trips describe that ladder, and the precision of its count depends on the dispersion and temporal dependence of the weights. Each variant adapts the ladder and proposal parameters separately under the same policy. For discovery alone, we also use damped multistart Newton and deduplicate solutions by root label.

\begin{table}[tb]
 \centering\footnotesize
 \setlength{\tabcolsep}{3pt}
 \caption{Force comparison and Newton discovery at comparable CPU times. Sampler entries summarize eight independent groups of five runs, and Newton entries summarize eight independent batches of starts. Entries are medians over groups or batches except for the relative root mean square error (RMSE) of the count, computed across fits against the corresponding reference. Sampler times include warmup, production, diagnostics, and the stochastic hot anchor when used. ESS/s uses the slowest root indicator in two dimensions and the stable fraction conditional on the cube in 10 dimensions.}
 \label{tab:ablation}
 \begin{tabular}{@{}rlrrrrr@{}}
 \toprule
 $d$ & Method & CPU s & Trips/s & ESS/s & RMSE (\%) & Roots found\\
 \midrule
 2 & Surrogate force & 0.45 & 6,327 & 1,546 & 0.98 & 9\\
  & Exact force & 0.44 & 6,191 & 1,563 & 0.85 & 9\\
  & Residual + weights & 0.45 & 6,955 & 1,155 & 1.94 & 9\\
  & Multistart Newton & 0.45 & -- & -- & -- & 9\\
 \addlinespace
 10 & Surrogate force & 2.34 & 467 & 82 & 2.62 & 1,933\\
  & Exact force & 2.39 & 280 & 108 & 7.19 & 1,144\\
  & Residual + weights & 2.38 & 729 & 163 & 6.09 & 3,063\\
  & Multistart Newton & 2.35 & -- & -- & -- & 46,234\\
 \addlinespace
 \bottomrule
 \end{tabular}
\end{table}

\begin{figure}[tb]
 \centering
 \includegraphics[width=\linewidth]{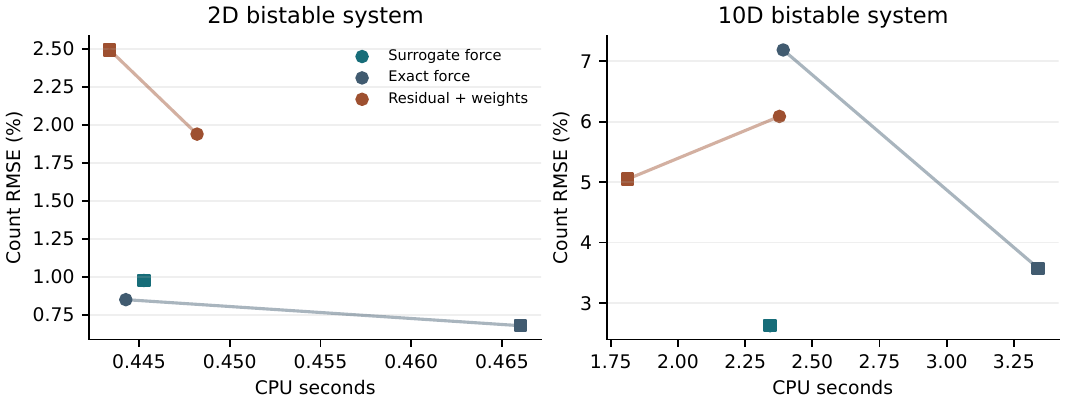}
 \caption{CPU cost and count error for the three sampling kernels in the two- and 10-dimensional benchmarks. Circles compare kernels at matched CPU time and squares at matched sweeps.}
 \label{fig:ablation}
\end{figure}

At matched CPU time in 10 dimensions, the surrogate achieved a count RMSE of $2.62\%$, lower than either alternative in Table~\ref{tab:ablation}. The paired bootstrap interval for the exact force's excess RMSE was $[0.84,7.08]$ percentage points, compared with $[0.06,6.18]$ for reweighting. The latter barely excludes zero, so the evidence for improvement over reweighting is marginal at this budget and tuning. In two dimensions, by contrast, both intervals include zero.

At equal sweeps in 10 dimensions, the exact force used 3.34 CPU seconds and gave an RMSE of $3.58\%$, while the surrogate used 2.34 seconds and gave $2.62\%$. At matched CPU time, however, both alternatives rank ahead of the surrogate on stable-class ESS/s. Reweighting led on round trips per second in that comparison, even though its count error was larger (Table~\ref{tab:ablation}). Its median determinant Kish weight fraction, the effective sample size of the weights divided by the number of draws, fell from $0.55$ in two dimensions to $0.31$ in 10.

Damped multistart Newton is more effective if the objective is a list of roots. For comparable CPU time it discovered a median of 46,234 of the 59,049 roots in 10 dimensions, whereas the surrogate sampler visited 1,933 certified branches. However, the Newton experiment gives no estimate of the missing roots or of the equilibrium distribution.

\subsection{Dimension scaling at fixed production sweeps}
\label{sec:chain-scaling}

The residual-cube certificate lets us test how a fixed production budget performs as the dimension increases. At $d=10,20,40,80$, we used the same warmup policy and anchoring method, with $\varepsilon=0.05$, 20 runs, 80,000 production sweeps per run and an eight-site block metric, while increasing the number of rungs from 16 to 24, 32 and 48, respectively.

\begin{figure}[tb]
 \centering
 \includegraphics[width=\linewidth]{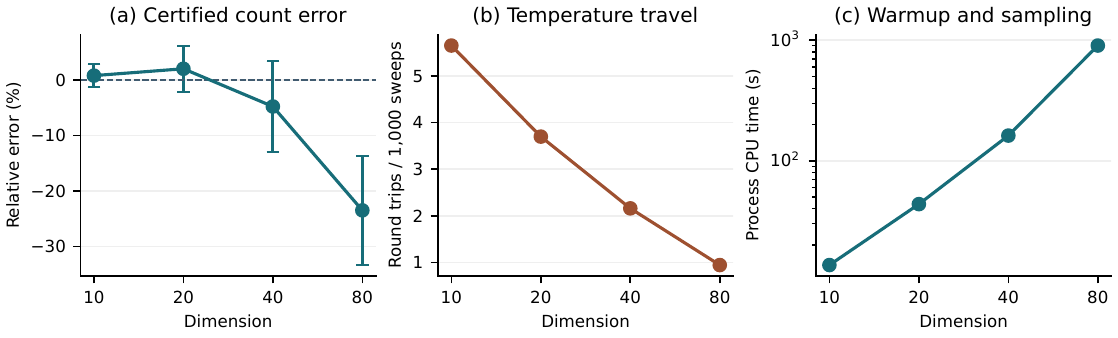}
 \caption{Periodic-chain scaling with the same production sweep budget and more temperature rungs at larger dimensions. (a) Cube-corrected relative count error $100(\widehat N_{\mathcal C}/3^d-1)$ with nominal 95\% Student intervals over 20 runs. The dashed line denotes zero error. (b) Full round trips per 1,000 production sweeps, using the total sweeps across all 20 runs. (c) Process CPU time for warmup and sampling.}
 \label{fig:chain-scaling}
\end{figure}

Even with 20 runs, the count interval at 80,000 sweeps missed in 80 dimensions, spanning $[0.667,0.864]$ times the certified count with a point estimate of $0.765$. Within a run, log normalizer estimates from the two halves differed by as much as $1.17$ log units. In 40 dimensions, by contrast, the independently seeded interval $[0.871,1.033]$ covered the reference, as did the 20-run budget study at the same sweep count. Appendix~\ref{supp:chain} gives the scaling point estimates in the smaller dimensions.

From 10 to 80 dimensions the interval width rose from $4.12\%$ to $19.69\%$ of the certified count, while round trips per 1,000 sweeps fell from $5.65$ to $0.94$. Sampler CPU time grew over the same range (Figure~\ref{fig:chain-scaling} and Table~\ref{tab:tuning}).

We tested 160 dimensions only at the pilot budget of 20,000 sweeps per run, with 64 rungs and five runs. The five runs completed only one full round trip in 422 CPU seconds, so the estimate of $0.282$ times the certified count is unreliable.

\subsection{Count stability across production budgets in 40 dimensions}
\label{sec:count-budget}

\begin{figure}[tb]
 \centering
 \includegraphics[width=\linewidth]{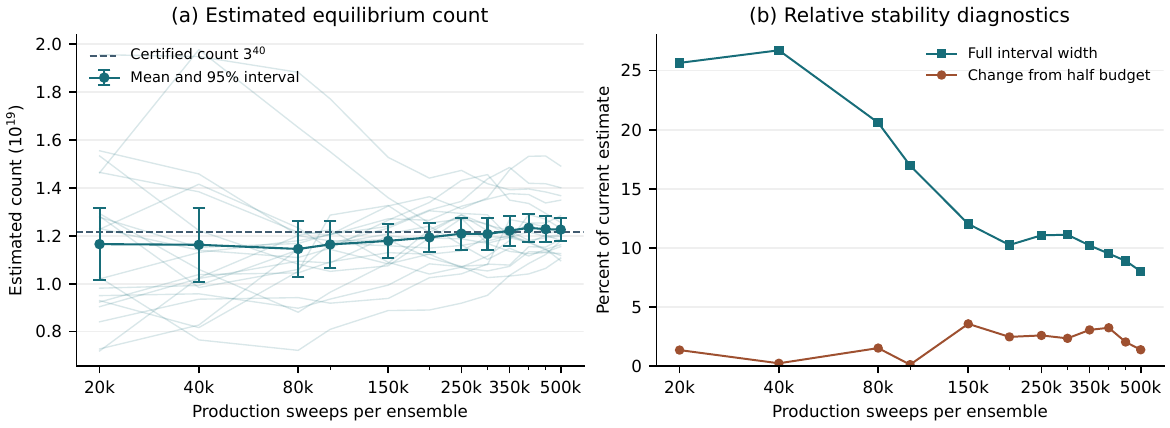}
 \caption{Cube-corrected counts at twelve nested budgets in 40 dimensions, including 50,000-sweep increments from 300,000 to 500,000. (a) Faint lines trace individual runs. Error bars are nominal 95\% Student intervals across 20 runs, and the dashed line marks the certified count $3^{40}$. (b) Full interval width and absolute change from half the budget, both relative to the estimate at the longer budget. Both diagnostics can be calculated without the certified count. Checkpoints within each run share a trajectory.}
 \label{fig:count-budget}
\end{figure}

All twelve intervals from the 20-run study in 40 dimensions contain the certified count. Each run used 32 rungs and 500,000 sweeps under the same settings. To isolate changes from the production draws, we use nested prefixes and hold the hot bridge fixed within each trajectory (Figure~\ref{fig:count-budget}). Five trajectories are shared with a smaller experiment, with new hot bridges drawn for the 20-run study.

With five runs the interval missed the count at 80,000 sweeps and included it at 200,000. With 20 runs the estimate at 500,000 sweeps was 100.82\% [96.78\%, 104.87\%] of the reference. Appendix~\ref{supp:chain} gives the corresponding estimates at the two earlier checkpoints.

Doubling the budget can leave the estimate nearly unchanged even when the interval misses the count. The five-run mean changed by only 0.17\% from 175,000 to 350,000 sweeps, yet the 2.20\%-wide interval at 350,000 sweeps excluded the certified count. With 20 runs the interval at that budget widened to 10.21\% of the estimate and included the count, exposing variation the smaller group missed. In a five-run scaling experiment at 80,000 sweeps, the interval also missed the count despite 887 full round trips.

At 500,000 sweeps the 20-run estimate changed by 1.38\% from its half-budget value, compared with an interval width of 8.02\%. The run-level log ratios had standard deviation $0.083$ and ranged from $-0.104$ to $0.204$. The interval width checks precision separately from the change on doubling. Section~\ref{sec:count-budget-80} shows what a doubling check can miss when a count estimate is still drifting.

\FloatBarrier
\subsection{Budget extension in 80 dimensions}
\label{sec:count-budget-80}

In 80 dimensions we continued the trajectories from the dimension sweep to 500,000 production sweeps, keeping their seeds, warmup and 48 rungs. We used the same twelve checkpoints as in 40 dimensions. Each trajectory kept its own fixed hot bridge, and the bridges were independent across runs. The initial comparison at 80,000 sweeps is the one in Figure~\ref{fig:chain-scaling}.

\begin{figure}[tb]
 \centering
 \includegraphics[width=\linewidth]{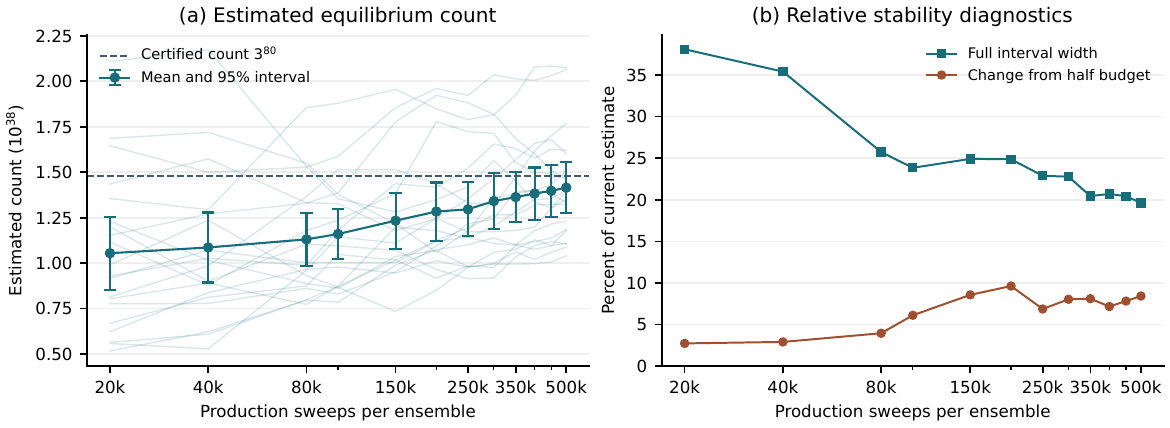}
 \caption{Cube-corrected counts across twelve nested budgets in 80 dimensions. (a) Faint lines trace individual runs, error bars are nominal 95\% Student intervals across 20 runs, and the dashed line marks the certified $3^{80}$. (b) The full interval width and absolute change from half the budget are given as percentages of the estimate at the longer budget and require no certified reference.}
 \label{fig:count-budget-80}
\end{figure}

The 80-dimensional mean climbed at every checkpoint, from $76.51\%$ of the certified count at 80,000 sweeps to $95.74\%$ at 500,000 (Figure~\ref{fig:count-budget-80}(a)). The intervals covered the reference from 300,000 sweeps onward, and the final interval was $86.34$--$105.14\%$ of the count.

The early underestimates would have passed a doubling check because the changes were small relative to the wide intervals. Even at 500,000 sweeps the mean moved by $8.42\%$ from half that budget, and the interval width was $19.63\%$ of the estimate. Both values exceeded the corresponding ones in 40 dimensions (Section~\ref{sec:count-budget}). Despite 12,383 round trips over 5,203 process CPU seconds, the estimate continued to drift. This drift was visible in the full checkpoint sequence.

\subsection{Calibration of count intervals}
\label{sec:coverage}

We check nominal coverage against finite-noise quadrature in two dimensions at 100,000 sweeps and against the exact cube-corrected count in 10 dimensions at 40,000 sweeps. In 10 dimensions each run has an independently randomized hot bridge. For each design in Table~\ref{tab:coverage}, we simulated 50 independent groups of 20 runs. Partitioning each group into disjoint sets of five gives 200 intervals, whereas using the full groups gives 50 intervals for 20 runs. The two sets share trajectories, so we assess the coverage of each group size separately.

\begin{table}[!htbp]
 \centering\footnotesize
 \setlength{\tabcolsep}{4pt}
 \caption{Coverage of nominal 95\% Student count intervals. Brackets enclose Wilson 95\% intervals for the coverage probability, in percent. Median count-interval widths in the last column are percentages of the reference for five and 20 runs, respectively.}
 \label{tab:coverage}
 \begin{tabular}{@{}lllc@{}}
 \toprule
 Design & Five runs & 20 runs & \shortstack{Relative\\width (\%)}\\
 \midrule
 2D, $\varepsilon=.05$, random & 189/200 [90.4, 96.9] & 45/50 [78.6, 95.7] & 4.26/1.68\\
 2D, $\varepsilon=.10$, random & 189/200 [90.4, 96.9] & 47/50 [83.8, 97.9] & 2.58/1.05\\
 2D, $\varepsilon=.20$, random & 187/200 [89.2, 96.2] & 48/50 [86.5, 98.9] & 1.50/0.64\\
 2D, $\varepsilon=.10$, equilibrium & 189/200 [90.4, 96.9] & 48/50 [86.5, 98.9] & 2.57/1.05\\
 10D, $\varepsilon=.05$, random & 186/200 [88.6, 95.8] & 49/50 [89.5, 99.6] & 15.55/6.45\\
 \bottomrule
 \end{tabular}
\end{table}

All Wilson intervals for empirical coverage include the nominal level of 95\%. With five runs the coverage frequencies across the two- and 10-dimensional designs were 93.0--94.5\%. In 10 dimensions the intervals narrowed substantially with 20 runs (Table~\ref{tab:coverage}). These experiments calibrate aggregate count intervals at the tested budgets, although the number of repeats limits how precisely we can estimate coverage.
\FloatBarrier

\section{Application demonstrations}
\label{sec:applications}
\subsection{Kuramoto oscillator networks}
\label{sec:kuramoto-results}

A phase-locked state is an equilibrium after removing the freedom to rotate all phases together. We count such states on average under perturbations to the natural frequencies. For $n$ oscillators, write $d=n-1$ and take $Q$ to have orthonormal columns spanning the zero-sum frequency subspace. An isotropic shift in that subspace is then $\varepsilon QG$ with $G\sim\mathcal N(0,I_d)$. Fixing one phase leaves a torus of volume $(2\pi)^d$, which gives the uniform hot normalizer. Projecting the frequency mismatch into the coordinates given by $Q$ yields the $d$-component residual $F$ for Eq.~\eqref{eq:count}. Each cold draw is a locked state at the frequencies implied by its residual, so we use those draws for winding and stability statistics. To estimate $N_\varepsilon$, we use the full ladder.

\paragraph{Degree-preserving rewiring}

Rewiring raised the estimated equilibrium count for all 12 graph pairs at 25 oscillators at both noise scales. Each pair consists of a degree-four ring lattice and a connected rewiring that preserves degrees. Within each pair we drew one centered frequency vector and used it on both graphs, with edge weights of $1/4$. We ran PT-MAKLA independently five times for each graph and noise scale. At $\varepsilon=0.08$ and $\varepsilon=0.15$ the geometric mean ratios were $4.1$ and $4.8$, with paired graph-bootstrap intervals of $[3.0,6.0]$ and $[4.1,5.9]$, respectively.

\begin{figure}[!tbp]
 \centering
 \includegraphics[width=\linewidth]{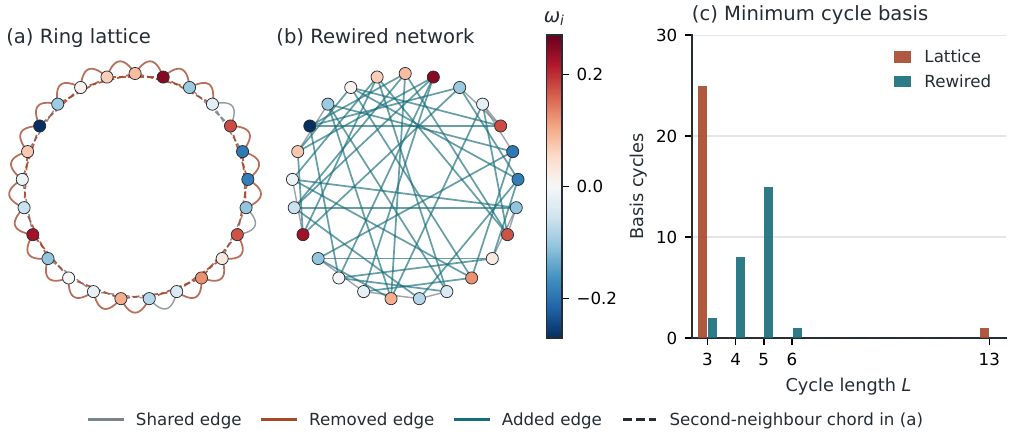}
 \caption{A degree-matched pair of 25-oscillator graphs used in the noise series. Panels (a) and (b) retain the same vertex positions and colours. Dashed chords connect second neighbours in the lattice. Red edges were removed, and teal edges were added. Panel (c) shows the lengths of all 26 cycles in a minimum cycle basis. The lattice has 25 triangles and one cycle of length 13. The rewired graph has 16 cycles of length five or six long enough for nonzero winding on the positive-cosine branch.}
 \label{fig:kuramoto-rewiring}
\end{figure}

Rewiring also changed the lengths of the basis cycles in the 25-oscillator pair followed across noise scales (Figure~\ref{fig:kuramoto-rewiring}). If the principal phase differences on a cycle of length $L$ lie in $(-\pi/2,\pi/2)$, their sum $2\pi q$ gives the winding number $q$ with $|q|<L/4$. Nonzero winding on that branch therefore requires $L\geq5$, a condition met by one lattice basis cycle and 16 rewired basis cycles. However, shared edges constrain the windings jointly, and the counts include unstable states, so whether those cycle lengths contribute to the higher count remains open.

\begin{figure}[!htbp]
 \centering
 \includegraphics[width=\linewidth]{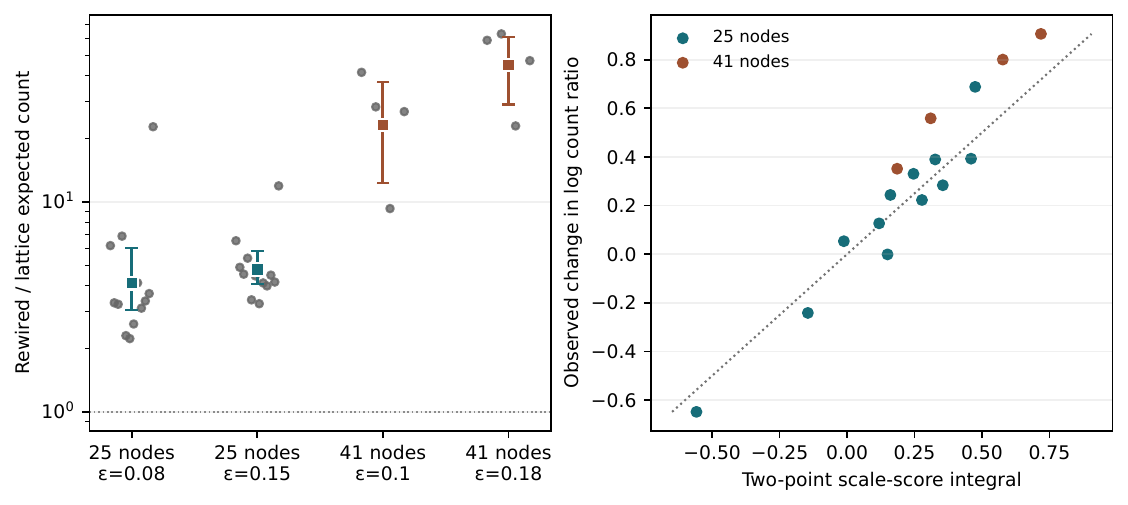}
 \caption{Equilibrium counts under isotropic frequency noise on degree-matched graphs. Left, circles denote graph pairs, squares give geometric mean ratios with paired 95\% bootstrap intervals, and the dotted line marks equality. Right, each of the 12 pairs at 25 oscillators and four pairs at 41 oscillators gives one point. The horizontal coordinate is the mean log-ratio slope at the two scales multiplied by the gap in log scale. We obtain the slopes from the cold residuals on the same ladders, so agreement checks internal consistency.}
 \label{fig:kuramoto-mesh}
\end{figure}

The estimated ratios were larger for four further pairs at 41 oscillators, and they depended strongly on the noise scale, rising from $23$ at $\varepsilon=0.10$ to $45$ at $\varepsilon=0.18$ (Figure~\ref{fig:kuramoto-mesh}). At the smaller scale, the rewired count estimates ranged from $2.67\times10^{11}$ to $2.31\times10^{12}$.

These ratios compare multiplicity under appreciable frequency noise. However, the zero-noise counts remain unresolved, even in the five-scale experiment for one fixed 25-oscillator pair (Appendix~\ref{supp:kuramoto-noise}).

For the 25-oscillator cases checked at warmer scales, the independent spanning-tree importance proposal agreed with the count estimates to within $8.4\%$ in point value. At colder scales, however, its weights concentrated, and we lack a similarly precise independent check of the large counts. For a separate 21-oscillator pair with one cycle in each graph, we could check winding distributions directly against a cycle census. At $\varepsilon=0.12$, the total variation distances were $0.014$ for the triangle and $0.017$ for the longer cycle.

\paragraph{Resolving a rare stable class}

\begin{figure}[!htbp]
 \centering
 \includegraphics[width=\linewidth]{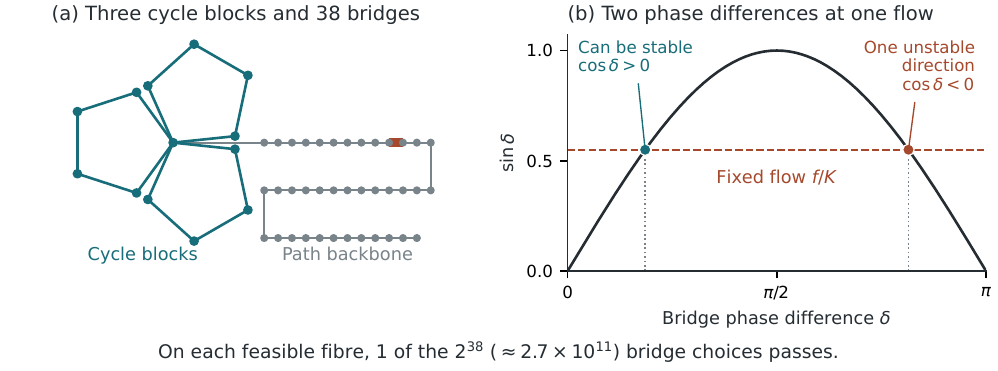}
 \caption{Two phase differences on a bridge of the 51-oscillator path cactus. Frequency balance across the cut fixes the bridge flow $f$. For a feasible regular residual, $f=K\sin\delta$ has two solutions modulo $2\pi$. The negative-cosine solution adds one unstable direction. Stability requires the positive-cosine solution on each of the 38 bridges and stability in each of the three cycle blocks. The highlighted bridge has $f/K=0.55$.}
 \label{fig:kuramoto-bridge}
\end{figure}

We tested whether conditioning could estimate a stable count when the sampler saw no stable states. The two 51-oscillator graphs have the same cycle blocks attached to star and path backbones. With five independent runs per graph at $\varepsilon=0.15$, each using 64 temperature rungs and 250,000 cold draws, the aggregate intervals contained the independent finite-noise references. Yet neither graph produced a stable draw. To be stable, a state needs the positive-cosine choice on all 38 bridges and a stable configuration in every cycle block (Figure~\ref{fig:kuramoto-bridge}).

The change of variables in Section~\ref{sec:count} gives equal conditional weight to all regular phase configurations at a fixed residual. For each saved residual we can thus sum over both bridge choices and count the stable choices in each small block. Each bridge contributes a factor of one half to the conditional stable probability. We multiply the block fractions and bridge factors, then average the resulting probabilities over saved residuals. Multiplying that average by the stepping-stone count gives the expected stable count in Table~\ref{tab:kuramoto-stable}.

Both conditioned intervals contain the corresponding reference in Table~\ref{tab:kuramoto-stable}. While the reference draws Gaussian frequency displacements independently of the phase chains, it shares the bridge and cycle calculation. Thus the comparison primarily checks how the runs sample residuals and estimate the total.

\begin{table}[htb]
 \centering
 \small
 \caption{Expected counts in the 51-oscillator graphs at $\varepsilon=0.15$, with 95\% intervals across five runs. The reference counts the small blocks using independent Gaussian frequency draws. Conditioning on 1,250 saved residuals per run yields the stable PT-MAKLA estimates. Neither graph produced a directly observed stable state.}
 \label{tab:kuramoto-stable}
 \begin{tabular}{lcccc}
  \toprule
  & \multicolumn{2}{c}{Aggregate count ($10^{15}$)} & \multicolumn{2}{c}{Stable count} \\
  \cmidrule(lr){2-3}\cmidrule(lr){4-5}
  Backbone & PT-MAKLA & Reference & Conditioned PT-MAKLA & Reference \\
  \midrule
  Star & 3.944 [3.780, 4.109] & 4.005 & 1.711 [1.612, 1.810] & 1.735\\
  Path & 3.030 [2.688, 3.372] & 3.091 & 1.321 [1.172, 1.470] & 1.335\\
  \bottomrule
 \end{tabular}
\end{table}
\FloatBarrier
\subsection{Higher-order ecology}
\label{sec:ecology-results}

Changing turnover rates can change the stability of a coexistence state without moving the state itself. For abundances $x>0$, per-capita growth polynomials $g_i$, and positive turnover rates $w_i$, the displaced dynamics are
\begin{equation}
 \dot x_i=w_i x_i\bigl(g_i(x)-Y_i\bigr),\qquad
 Y\sim\mathcal N(0,\varepsilon^2 I).
 \label{eq:ecology-displaced-growth}
\end{equation}
Every positive equilibrium satisfies $g(x)=Y$ under either turnover assignment. We call a root \emph{affected} if two assignments of the same turnover rates give different numbers of eigenvalues with positive real part in $\operatorname{diag}(w_i x_i)Dg(x)$. Even an equilibrium that remains unstable under both assignments can meet this definition. Equation~\eqref{eq:count} on positive abundances gives the mean feasible count. Adding the affected indicator to the integral gives the mean affected count, and its ratio to the mean feasible count is the affected share. We estimate that share with cold draws, then multiply it by the stepping-stone total to obtain the affected count. The runs use a normalized pair-mixture reference in log abundance coordinates with the physical growth residual (Appendix~\ref{app:ecology}).

\paragraph{Independent control at 12 species}
A complete census on a 12-species network provides a control for PT-MAKLA and sequential Monte Carlo (SMC). The network has six species pairs on a ring, coupling $0.22$, $\varepsilon=0.12$, and a matched turnover range of $e^4$. After eliminating the linear pair totals, we solve six coupled cubics for each of 512 independent Gaussian displacements. Since the disjoint complex root enclosures reach the global degree bound $3^6=729$ for each displacement, we can check feasibility for every root.

Among 128,014 positive roots, interval spectra certify 46 affected cases, with two classifications unresolved. To bracket the affected count, we assign both unresolved roots first to the unaffected class and then to the affected class. For each assignment, the census intervals in Table~\ref{tab:small-ecology} include variation across Gaussian displacements.

\begin{table}[tb]
 \centering\small
 \caption{Expected feasible and affected counts per growth-rate displacement in the 12-species control. Brackets give nominal 95\% intervals clipped at zero where necessary. The PT-MAKLA rows use 20 runs and the SMC row uses five populations. The two census rows correspond to assigning both unresolved roots to either the unaffected or affected class. SMC observed no affected states, so there is no reported between-run interval for that count.}
 \label{tab:small-ecology}
\begin{tabular}{@{}lll@{}}
\toprule
Method & Expected feasible & Expected affected\\
\midrule
Census, lower assignment & 250.03 [247.96, 252.10] & 0.0898 [0.0627, 0.1170]\\
Census, upper assignment & Same feasible count & 0.0938 [0.0662, 0.1213]\\
PT-MAKLA, 33,000 sweeps & 239.78 [224.42, 255.14] & 0.0508 [0.0156, 0.0861]\\
PT-MAKLA, 2,112,000 sweeps & 250.61 [248.57, 252.65] & 0.0813 [0.0741, 0.0885]\\
SMC, 2,048 particles & 282.67 [0.00, 612.78] & Zero observed\\
\bottomrule
\end{tabular}
 \space 
\end{table}

Both samplers covered the census mean for the feasible count, although the SMC interval was wide. However, affected roots were rare. They accounted for only about $0.036\%$ of the pooled positive census roots ($46$--$48$ of $128{,}014$), and only $42$--$44$ of the 512 displacements had any. SMC recorded no affected observations, while PT-MAKLA recorded 36 across 20 runs at 33,000 sweeps per run.

\begin{figure}[tb]
 \centering
 \includegraphics[width=\linewidth]{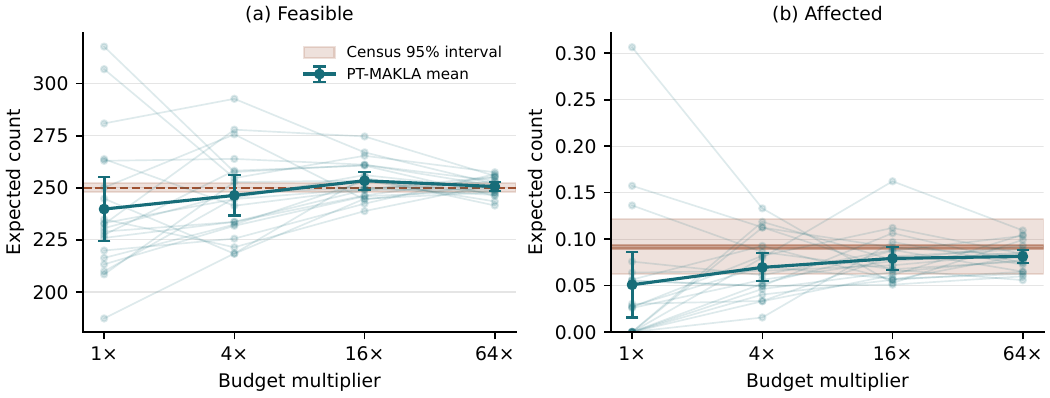}
 \caption{Nested PT-MAKLA budgets in the 12-species control, from 33,000 to 2,112,000 sweeps per run. Faint curves trace the 20 runs. Error bars show nominal 95\% Student intervals with lower endpoints clipped at zero. In the affected panel, the dark band spans the two census point estimates for the unresolved classifications. The lighter shading spans the envelope of their displacement-sampling intervals.}
 \label{fig:ecology-budget}
\end{figure}

\paragraph{Sampling budget}
We used 20 independent PT-MAKLA runs with the same initialization law, warmup and target, including five runs from the smaller experiment and 15 additional runs. The nested checkpoints were at $1$, $4$, $16$, and $64$ times 33,000 sweeps (Figure~\ref{fig:ecology-budget}). Stepping stones use every sweep, while the affected indicator uses every fourth cold draw, with the same thinning phase as in the smaller experiment. The sampler intervals measure variability across runs, whereas the census bands measure variability across independent displacements.

The affected-count estimate was about 45\% below the census point estimates at 33,000 sweeps, and the gap narrowed to 9--13\% after a $64\times$ increase in budget. The longer runs recorded 3,425 affected observations in 2,054 separate episodes. Both sampler intervals lie below the census point estimates, yet both census intervals contain the entire longer-budget sampler interval (Table~\ref{tab:small-ecology}). The Welch envelope for sampler minus census is $[-0.0408,0.0194]$, so there is too much census uncertainty to resolve the remaining difference. The census took 142 CPU seconds, compared with 9,569 CPU seconds in total for the longest PT-MAKLA experiment.

At 64 species, the two samplers differed by factors of about four for the feasible count and eleven for the affected count. However, we have no independent census at that size, and the rare-class estimate was sensitive to budget in the 12-species control, so we treat the larger comparison as a stress test. Appendix~\ref{app:ecology-methods} reports it alongside the higher-budget SMC test at 12 species.

\begin{figure}[!tbp]
 \centering
 \includegraphics[width=\linewidth]{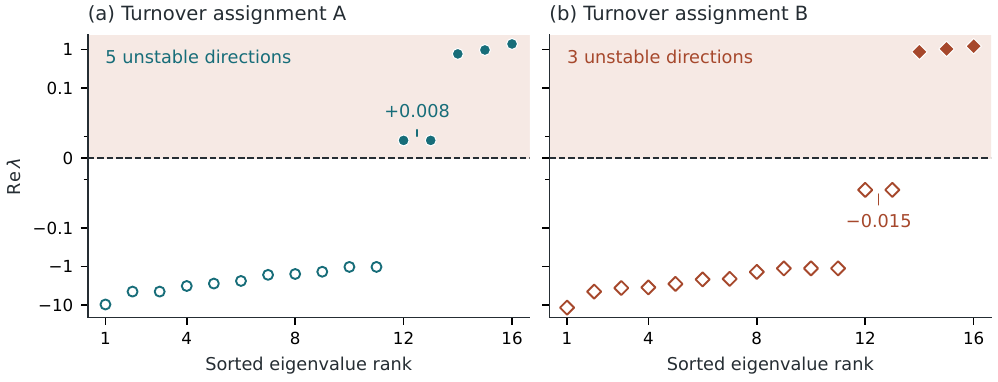}
 \caption{Real parts of the community Jacobian eigenvalues at the same displaced coexistence equilibrium in a separate 16-species model. The two assignments permute the same turnover rates. The conjugate pair at ranks 12--13 moves from $+0.008$ in (a) to $-0.015$ in (b), reducing the number of unstable directions from five to three. Points are midpoints of certified enclosures. The largest enclosure radii are at most $5.0\times10^{-13}$ in (a) and $2.5\times10^{-13}$ in (b), over $10^{10}$ times smaller than the separation of about $0.023$ between those real parts. The vertical axis is linear near zero and logarithmic farther away.}
 \label{fig:ecology-turnover-spectrum}
\end{figure}

An affected state can remain unstable under both assignments. For two displaced equilibria in separate heterogeneous 16-species networks, certified interval spectra give index changes $5\to3$ and $6\to4$ under a matched turnover-rate range of approximately $1.5$. In the first example a conjugate pair crosses into the stable half-plane, but three directions remain unstable (Figure~\ref{fig:ecology-turnover-spectrum}).

\FloatBarrier

\section{Limitations and outlook}
\label{sec:outlook}

The noise scale sets both the size of the displacement and the difficulty of the sampling problem. Under isotropic Gaussian noise the perturbation norm is typically of order $\varepsilon\sqrt d$. Reducing $\varepsilon$ can reduce smoothing bias, but it can also sharpen residual barriers that hinder travel. Moreover, each proposal still needs an endpoint determinant. While sparse factorization can lower that cost, factorization alone leaves the exchange and exploration problem illustrated by the largest ecology runs (Appendix~\ref{app:ecology-scaling}).

The budget comparisons in Sections~\ref{sec:count-budget} and~\ref{sec:count-budget-80} show why we check variation between runs and drift across several budgets. To look for bias shared across prefixes, we can compare half-run normalizer estimates and compare runs from independent initializations. Where references are available, we check the total count and class-indicator distributions separately. The limit in Proposition~\ref{prop:uniform-roots} requires regular isolated roots, so singular zeros, boundary roots and continua of equilibria require a separate analysis.

\paragraph{Conclusion}
The determinant-corrected residual ensemble lets us estimate counts and equilibrium characteristics when a full census is impractical. However, the chain experiments show that the total can be accurate even when the stable class is absent from the sample. In an uncalibrated setting we recommend starting with at least 20 independent runs, tracking the count over nested budgets and judging the width of its interval against the application's precision requirement. If the model provides a tractable decomposition, as in the oscillator graphs with bridges, conditional class probabilities can recover a rare count. Reliable normalization in high dimensions and estimation of rare classes without such a decomposition remain open.

\paragraph{Code and data availability}
The \texttt{pyTEMPEH} repository contains the sampler, experiment scripts and reference inputs, together with the configurations and instructions for regenerating the numerical results. It is available at \url{https://github.com/infamoussoap/pyTEMPEH}.

\appendix
\section{Certificates and coordinate changes}
\label{app:applications}

\subsection{Periodic-chain residual cube}

\begin{lemma}[Uniform residual cube and index law]\label{lem:residual-cube}
For the periodic chain \eqref{eq:periodic-chain} with $d\geq3$, $F(x)=y$ has exactly $3^d$ roots for every $\norm{y}_\infty\leq0.208$. There is one regular root in each product of the intervals $[-1.15,-0.6]$, $[-0.5,0.5]$, and $[0.6,1.15]$. The instability index equals the number of central intervals. Under uniform sampling on these roots it has law $\operatorname{Binomial}(d,1/3)$. For any $y$, the number of distinct roots is at most $3^d$.
\end{lemma}
\begin{proof}
On a center face of a product box the component of $F$ has the outward sign with magnitude at least $0.210$. On the inner face of an outer interval the inward margin is at least $0.209$, and at the far face it is at least $1.15^3-1.15=0.370875$. All signs persist after subtracting $y$. Change the signs of the outer components to obtain an outward vector field on all faces, and project a step in the opposite direction back to the box. Brouwer's fixed point theorem gives an interior zero. The center diagonals of $DF$ are at least $0.15$, the outer diagonals are at most $-0.18$, and the off-diagonal absolute row sum is $0.10$. The Jacobian averaged along any segment in the box is strictly diagonally dominant, proving uniqueness and regularity.

For the global bound, reduce $x_i^3$ to an affine expression in the quotient by the polynomial equations $F_i-y_i=0$. This reduces total degree, so monomials with every exponent at most two span the quotient. Its dimension is at most $3^d$. Evaluation functionals at distinct roots are independent because products of linear factors separate any finite set of distinct points, giving the desired bound. The Jacobian is symmetric and remains nonsingular as its off-diagonals are scaled down to zero at fixed diagonal. Its positive eigenvalue count therefore equals the number of center coordinates. Counting boxes with $j$ central entries gives $\binom dj 2^{d-j}$ roots of index $j$.
\end{proof}

The product boxes also give a practical label for a draw with residual in the cube. Counting the center coordinates in the certified box gives the instability index without a Newton convergence check.

\subsection{Kuramoto coordinates and block conditioning}
\label{app:kuramoto}

We remove the phase rotation by choosing a reference vertex, but keep the noise isotropic in the zero-sum frequency subspace. For the oscillator model $\dot\theta_i=\omega_i+\sum_j K_{ij}\sin(\theta_j-\theta_i)$, we take symmetric edge weights and center the natural frequencies. With $B_r$ the oriented incidence matrix after removing the reference row and $K_e$ the diagonal matrix of edge weights, the pinned residual is $F_r(\theta)=\omega_r-B_rK_e\sin(B_r^\top\theta)$ with Jacobian $-B_rK_e\operatorname{diag}(\cos(B_r^\top\theta))B_r^\top$. By congruence, this signed Laplacian minor has the inertia of the linearization modulo rotation.

We use the orthonormal residual coordinates $Q^\top F_{\rm full}$ for the noise. Reconstructing the missing residual component from $F_r$ has Gram matrix $I+\mathbf1\mathbf1^\top$ with determinant $n$. Because projection onto orthonormal coordinates preserves volume on the zero-sum subspace, the determinant in the corrected weight is $\sqrt n$ times $\abs{\det DF_r}$.

On a tree, balance of the centered frequencies fixes each edge flow. A flow strictly within capacity has two possible phase differences with opposite cosine signs. Since the pinned incidence matrix is invertible, each assignment gives one equilibrium, and the inertia counts the negative cosines. For cycle blocks joined by bridges, we can therefore sum the two choices at each bridge exactly. The area formula gives equal conditional weight to all regular phase preimages for a fixed residual, so the stable fraction is the product of one half per bridge and the stable fractions within the cycle blocks.

\subsection{Positive abundances and coordinate volume}
\label{app:ecology}

One way to represent positive abundances on a bounded domain is to set $z_i=x_i/(1+\sum_j x_j)$ and $z_0=1/(1+\sum_j x_j)$ for $x_i>0$. The inverse uses $x_i=z_i/z_0$ and $z_0=1-\sum_i z_i$. From the unit simplex formula and the matrix determinant lemma, the free simplex coordinates have volume $1/d!$ and $\abs{\det(\partial x/\partial z)}=z_0^{-(d+1)}$. The physical residual in these coordinates is $g(z/z_0)$, with $g$ the per-capita growth map. Although homogenizing a degree-$p$ polynomial to $z_0^p g(z/z_0)$ retains the interior roots, it changes the finite-noise count.

For the experiments we use $y_i=\log x_i$ and keep the physical growth residual. In these coordinates the cold density includes the volume factor $\exp(\sum_i y_i)$, while a normalized pair-mixture reference supplies the hot weight.

\section{Implementation and tuning}
\label{app:implementation}

The \texttt{pyTEMPEH} package implements Tempered Equilibrium Hunting with a Python interface for configuring a double-precision C++17 sampler and reporting progress. Each worker advances one full ladder and updates every rung once per sweep. Every ten sweeps we attempt one odd or even exchange round.

In warmup we adapt the temperature gaps using adjacent exchange rates, the local metric using a regularized pooled position covariance, and the step sizes toward 90\% acceptance. The metric can be diagonal or block-structured in network coordinates. Once warmup ends, we freeze these settings for production. The long periodic validations, dimension and budget sweeps, rung diagnostics and 12-species budget study use 20 runs. We use five for the two-dimensional benchmark, shorter periodic experiments and individual force comparisons. The coverage experiment checks both group sizes.

\paragraph{Benchmark normalizers}
The positive hottest inverse temperatures in the two-dimensional benchmark are $0.01$, $0.04$, and $0.16$ in increasing order of $\varepsilon$. To evaluate the hot integral, we split at determinant zeros and apply Gauss--Jacobi weights at the fractional-power endpoints. A separate quadrature gives the cold reference, with cell masses from integrals over the nine Voronoi cells.

For the periodic chains, the hot residual scale is $0.5$, corresponding to $\beta_K=0.01$ or $0.04$. After normalizing the product of decoupled one-dimensional targets by quadrature, we use 20,000 independent draws per run to bridge to the coupled hot target. The resulting hot normalizer supplies the starting value for the stepping-stone product.

\paragraph{Application references}
The Kuramoto calculations use uniform torus measure as the hot reference, while the ecological PT-MAKLA and SMC comparisons share a normalized product of Gaussian pair mixtures. We tune the SMC ladder independently and freeze it before sampling. The 12-species pilot cost 2.4 CPU seconds.

\begin{table}[tb]
 \centering\footnotesize
 \setlength{\tabcolsep}{4pt}
 \caption{Production settings per independent run or particle population. Parallel tempering attempts exchanges every ten sweeps. The long periodic experiments and dimension sweep from 10 to 80 use eight workers. Kuramoto mesh times are wall-clock times for the indicated group of runs. CPU timings are marked. A dash means the time is not reported here.}
 \label{tab:tuning}
 \begin{tabular}{@{}llrrll@{}}
 \toprule
 System/method & $\varepsilon$ & Rungs & \shortstack{Sweeps or\\particles} & Hot law & Time (s)\\
 \midrule
 2D, both starts & 0.05 & 8 & 20,000 & Quad. & 0.16 \\
 2D, both starts & 0.05 & 8 & 100,000 & Quad. & 0.60 \\
 2D, both starts & 0.10 & 8 & 20,000 & Quad. & 0.16 \\
 2D, both starts & 0.10 & 8 & 100,000 & Quad. & 0.59--0.60 \\
 2D, both starts & 0.20 & 8 & 20,000 & Quad. & 0.16 \\
 2D, both starts & 0.20 & 8 & 100,000 & Quad. & 0.59 \\
 10D chain & 0.05 & 16 & 40,000 & Bridge & 1.9 \\
 10D chain & 0.05 & 16 & 160,000 & Bridge & 4.0 \\
 10D chain & 0.10 & 16 & 40,000 & Bridge & 1.9 \\
 20D chain & 0.05 & 24 & 40,000 & Bridge & 6.8 \\
 20D chain & 0.05 & 24 & 120,000 & Bridge & 12.0 \\
 20D chain & 0.10 & 24 & 40,000 & Bridge & 7.0 \\
 \addlinespace
 Chain 10--80, scaling & .05 & 16--48 & 80,000 & Bridge & 13.6--905 CPU\\
 Chain 160, pilot & .05 & 64 & 20,000 & Bridge & 422 CPU\\
 Chain 10/20, rung checks & .05 & 16/24 & 40,000 & Bridge & --\\
 Chain 10, stability & .05 & 16 & 16,000,000 & Bridge & 631 CPU\\
 Kuramoto 25, series & .05--.22 & 42 & 35,000 & Uniform & --\\
 Kuramoto 21 & .12 & 54 & 90,000 & Uniform & 37\\
 Kuramoto 25 & .08/.15 & 42 & 35,000 & Uniform & 864 (group)\\
 Kuramoto 41 & .10/.18 & 52 & 50,000 & Uniform & 1,194 (group)\\
 Kuramoto 51 & .15 & 64 & 250,000 & Uniform & 401--402\\
 Ecology 12 PT & .12 & 32 & 33,000 & Pair mix. & 48 CPU\\
 Ecology 12 PT, $64\times$ & .12 & 32 & 2,112,000 & Pair mix. & 9,569 CPU\\
 Ecology 12 SMC & .12 & 23 stages & 2,048 & Pair mix. & 37 CPU\\
 Ecology 12 SMC, larger & .12 & 23 stages & 8,192 & Pair mix. & 228 CPU\\
 Ecology 128 PT & .12 & 70 & 14,000 & Pair mix. & 440--465\\
 Ecology 256 PT & .12 & 82 & 10,000 & Pair mix. & 1,009--1,217\\
 \bottomrule
 \end{tabular}
\end{table}
\FloatBarrier
\section{Exploratory large-ecology runs}
\label{app:ecology-scaling}

The runs at 128 and 256 species suggest that stronger coupling can raise the affected share while lowering the affected count. Yet across four settings we recorded no full round trips. At 256 species and coupling $0.30$, half-run log normalizers differed by up to $4.36$ (about $78$-fold). The share was about $37\%$ as a ratio of estimated counts, compared with $24\%$ when averaged across chains. Given this instability, the estimates indicate only a direction of change. They cannot resolve a threshold for the share or calibrate absolute counts.

\begin{figure}[htbp]
 \centering
 \includegraphics[width=\linewidth]{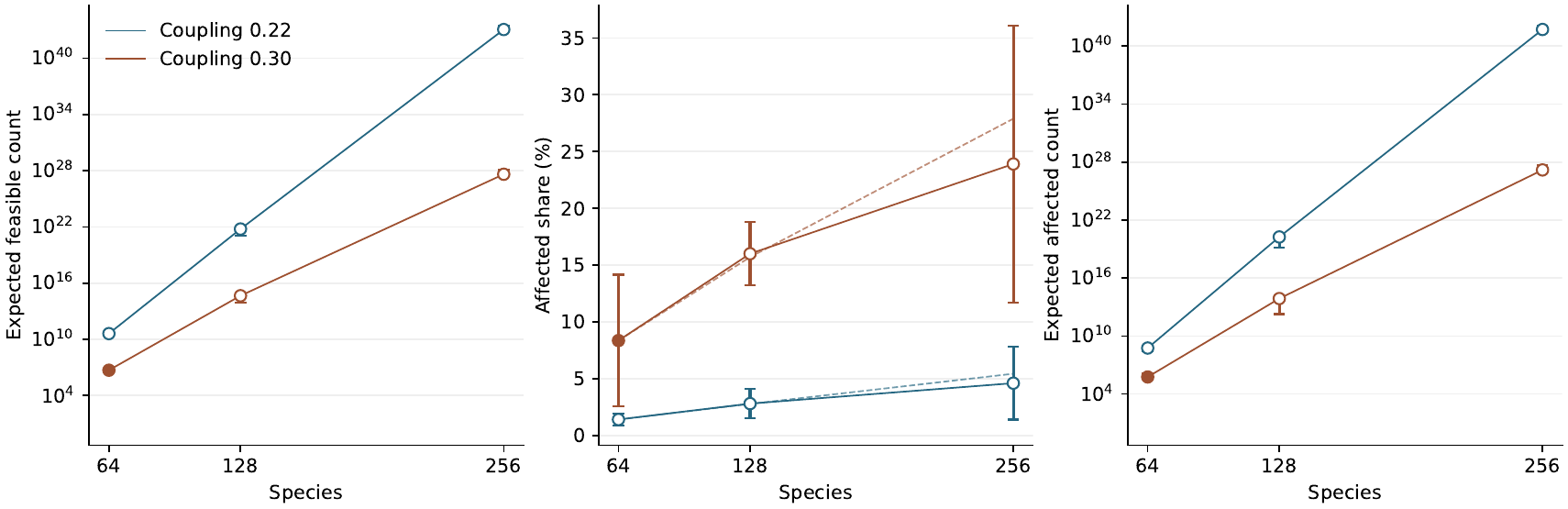}
 \caption{Exploratory effects of growth noise. The 64-species estimates use local-chord fits at both couplings. Dashed curves give the affected-share prediction for disconnected copies. Hollow markers flag zero round trips or a difference greater than one between half-run log counts. Nominal intervals summarize variation across runs, and the log axes omit count endpoints at or below zero.}
 \label{fig:ecology-scaling}
\end{figure}

\FloatBarrier
\section{Supplementary material}
\subsection{Periodic-chain coverage diagnostics}
\label{supp:chain}

On each inverse fibre, we approximate its determinant by the value at the undisplaced root. To predict the mass of an instability index at a warm rung, we average $|\det DF(r)|^{\beta-1}$ over independently sampled nominal branch labels of that index. We multiply by the exact number of corresponding branches, then normalize across indices. For the comparison we use the frequencies classified by the certified boxes in Appendix~\ref{app:applications}. Table~\ref{tab:warm-index} gives the cold and selected warm-rung means and predictions. Because few draws fall in the cube at the hottest rungs, the recorded sample sizes matter when judging those empirical frequencies.

\begin{table}[tb]
 \centering\small
 \caption{Conditional instability index per dimension and the nominal determinant prediction, evaluated in 20 runs of 40,000 sweeps in each dimension. The last column compares the observed and predicted histograms at the selected warm rung.}
 \label{tab:warm-index}
 \begin{tabular}{@{}rrrrr@{}}
 \toprule
 $d$ & Warm $\beta$ & Cold mean (prediction) & Warm mean (prediction) & Warm TV\\
 \midrule
 10 & 0.46 & 0.339 (0.333) & 0.420 (0.419) & 0.010\\
 20 & 0.43 & 0.328 (0.333) & 0.421 (0.424) & 0.018\\
 \bottomrule
 \end{tabular}
\end{table}

\begin{figure}[!htbp]
 \centering
 \includegraphics[width=\linewidth]{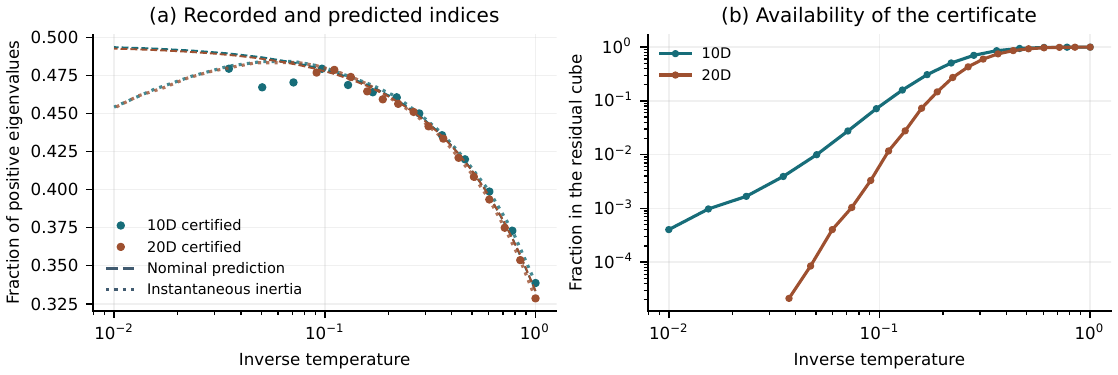}
 \caption{Rung spectra and the local determinant approximation for 20 runs in each dimension. In panel (a), points give branch-index frequencies conditional on the certified cube, and dashed lines give the determinant prediction. Dotted curves give instantaneous inertia, which can be evaluated outside the cube without assigning a root branch.}
 \label{fig:rungs}
\end{figure}

\begin{figure}[!htbp]
 \centering
 \includegraphics[width=.85\linewidth]{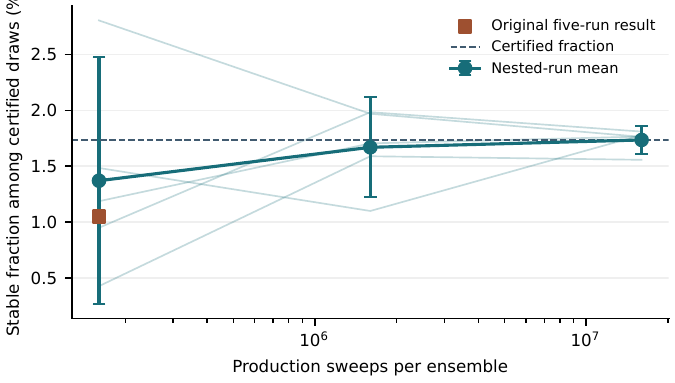}
 \caption{Stable fraction in 10 dimensions at nested budgets in the five-run experiment. The dashed line shows the exact fraction $(2/3)^{10}$. Error bars are nominal 95\% Student intervals at each checkpoint. The series retain every nineteenth cold draw.}
 \label{fig:stability-budget}
\end{figure}

In the five-run stability experiment in 10 dimensions, the stable fraction reached $1.669\%$ [$1.221\%$, $2.117\%$] at 1.6 million sweeps per run. It reached $1.735\%$ [$1.610\%$, $1.861\%$] at 16 million. Figure~\ref{fig:stability-budget} shows the intervening checkpoints.

At 80,000 sweeps, the cube-corrected scaling estimates in 10, 20 and 40 dimensions were $1.008$, $1.020$ and $0.952$ times the certified counts, respectively (Figure~\ref{fig:chain-scaling}).

In the separate 20-run budget study in 40 dimensions, the estimate was 94.18\% of the reference at 80,000 sweeps, with a 95\% interval of 84.48--103.88\%. By 200,000 sweeps the estimate had risen to 98.15\% [93.12\%, 103.17\%] (Figure~\ref{fig:count-budget}).

\FloatBarrier
\subsection{Additional ecology comparison diagnostics}
\label{app:ecology-methods}

\paragraph{Higher-budget SMC at 12 species}
Even with the larger SMC budget we observed just three affected particles from two founding lineages. We increased the population size from 2,048 to 8,192 and the Metropolis-adjusted Langevin moves per stage from 24 to 40. All five populations used the same independently tuned, frozen 23-stage ladder and reference as in the smaller experiment. Their total cost was 228 CPU seconds.

The feasible estimates ranged from 145 to 301 across populations, with a mean of $207.45[126.11,288.80]$. For the affected count, the estimate was $0.0167[0,0.0490]$. Its interval fell below both independent census intervals for that class.

\paragraph{Matched-budget 64-species stress test}
The 64-species stress test joins 32 species pairs by a cycle and local chords. Eliminating the pair totals leaves 32 coupled cubics, so a generic total-degree homotopy would track $3^{32}\approx1.85\times10^{15}$ complex paths per displacement. A sparse or structure-exploiting construction, however, can have a smaller path budget. We fix coupling at $0.22$ and growth noise at $0.12$ and compare two assignments of the same turnover rates with range $e^4$.

Each method uses five independent runs and the same pair-mixture reference fitted to earlier draws. PT-MAKLA uses 64 rungs and 31,000 production sweeps per run, while SMC uses 1,536 particles and 61 stages per population. The SMC ladder pilot took 78 CPU seconds. Production times exclude the pilot and the reference fit.

At comparable production cost, PT-MAKLA estimated $3.32\times10^{10}$ feasible equilibria in 856 CPU seconds, and SMC estimated $7.99\times10^9$ in 787 seconds. The corresponding affected counts were $3.60\times10^8$ and $3.18\times10^7$. PT-MAKLA recorded 27 round trips and 108 affected observations. In SMC, the 46 affected particles came from 12 founding lineages across the five populations.

The small number of founding families is visible in the lineage effective sample size $1/\sum_i a_i^2$, where $a_i$ is a founding-family fraction. It was only 3.2--5.8 per population of 1,536, even when the Kish ESS of incremental weights, $(\sum_i v_i)^2/\sum_i v_i^2$ for weights $v_i$, was high. In a shorter importance sampling comparison, a targeted proposal drew more affected roots. However, one draw contributed 81\% of a batch's affected estimate. The minimum weight ESS for that class was 1.49 for targeting and 2.17 for the triangular proposal. The importance sampling timings include the cost of fitting the targeted proposal.

\begin{figure}[!htbp]
 \centering
 \includegraphics[width=\linewidth]{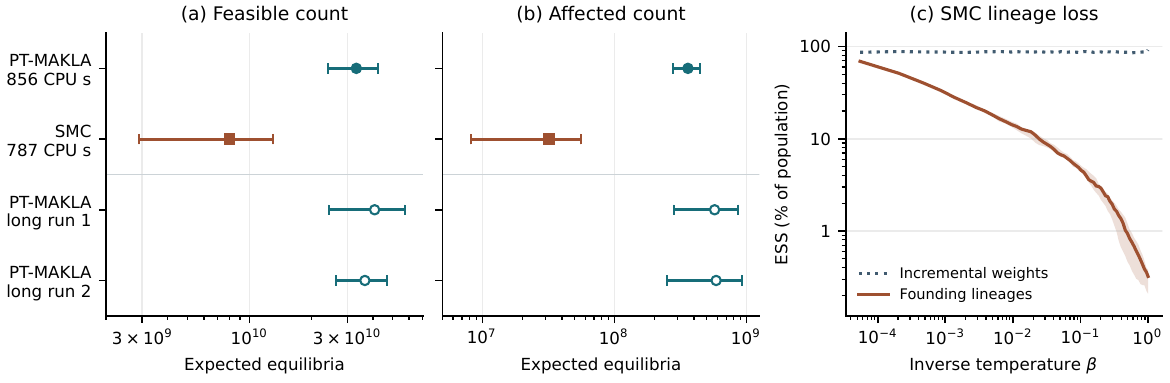}
 \caption{Counts and particle ancestry in the 64-species stress test. The first two panels show estimates and nominal 95\% intervals across five runs for each matched-budget method and two longer PT-MAKLA experiments. The matched methods share the fitted reference, and the plotted SMC cost excludes its ladder pilot. The right panel shows median incremental-weight and lineage ESS in the five extended SMC runs. Shading marks the lineage range.}
 \label{fig:ecology-comparison}
\end{figure}

The affected count remained sensitive to the PT-MAKLA budget. Three experiments estimated between $3.6\times10^8$ and $5.9\times10^8$. The 856-second interval $[2.78,4.41]\times10^8$ excluded both longer-budget estimates. The independent census at 12 species shows that round trips can coexist with poor coverage of the affected class. At 64 species, without a census, the intervals cannot reveal class mass that none of the runs visit.

\subsection{A fixed oscillator pair across five noise scales}
\label{supp:kuramoto-noise}

We selected the pair with the smallest seed among the 25-oscillator pairs before running the five-scale experiment. The graphs and natural frequencies stayed fixed, with five independent runs for each graph and scale. For the ratio of the two Gaussian-averaged counts, we form delta-method intervals on the log scale. We exponentiate their endpoints to express Monte Carlo uncertainty for this one pair.

Both count estimates fell across the sampled scales, while the rewired-to-lattice ratio roughly doubled from $\varepsilon=0.08$ to $0.22$. The intervals for the two smallest scales overlap (Table~\ref{tab:noise-series}). The series leaves the zero-noise ratio undetermined.

\begin{table}[H]
 \small\centering
 \caption{Rewired-to-lattice ratios for one pair of 25-oscillator graphs across five noise scales. The last two columns count complete replica round trips for the lattice and rewired ladders.}
 \label{tab:noise-series}
 \begin{tabular}{@{}rrrrr@{}}
 \toprule
 $\varepsilon$ & Rewired/lattice & Nominal 95\% interval & Lattice trips & Rewired trips\\
 \midrule
 0.05 & 2.74 & [2.05, 3.66] & 377 & 484\\
 0.08 & 2.50 & [2.03, 3.08] & 491 & 636\\
 0.12 & 4.38 & [3.76, 5.11] & 677 & 814\\
 0.15 & 5.17 & [4.68, 5.71] & 827 & 1025\\
 0.22 & 5.25 & [4.72, 5.84] & 1097 & 1410\\
 \bottomrule
 \end{tabular}
\end{table}

\subsection{Morse index in the oscillator cold samples}
\label{supp:kuramoto-morse}

\begin{figure}[!htbp]
 \centering
 \includegraphics[width=.88\linewidth]{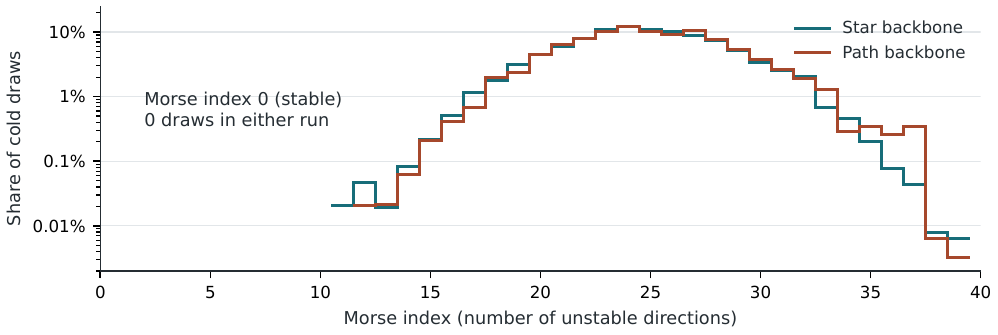}
 \caption{Observed Morse index, the number of unstable directions, at isotropic noise scale $\varepsilon=0.15$. The index sums the negative-cosine bridge choices and the unstable directions within cycle blocks. Each graph contributes 1,250,000 cold draws from five runs, with no observations at the stable index zero. The logarithmic scale shows positive frequencies only.}
 \label{fig:kuramoto-morse}
\end{figure}

In the cold samples for the two 51-oscillator graphs, observed indices concentrate far from zero (Figure~\ref{fig:kuramoto-morse}). Since neither graph produced a stable draw, we estimate the stable counts in Table~\ref{tab:kuramoto-stable} with the conditional calculation over block choices.

\FloatBarrier
\bibliographystyle{plainnat}
{\small\bibliography{references}}
\end{document}